\documentclass[11pt]{amsart}
\usepackage{amsmath,amssymb,amsthm}
\usepackage{graphicx}
\usepackage{tikz}
\usetikzlibrary{arrows.meta,decorations.markings}
\usepackage[margin=2.7cm]{geometry}

\def\be{\begin{equation}}
\def\ee{\end{equation}}
\def\ds{\displaystyle}
\def\RR{\mathbb{R}}
\def\NN{\mathbb{N}}
\def\CC{\mathbb{C}}
\def\D{\mathcal{D}}
\newcommand{\rfb}[1]{\eqref{#1}}
\newcommand{\eps}{\varepsilon}
\newcommand{\Hpp}{{\mathcal H}_{pp}}
\newcommand{\Hac}{{\mathcal H}_{ac}}
\newcommand{\FF}{{\mathcal F}}
\newcommand{\Ltwok}{L^2_k}
\newcommand{\conj}[1]{\overline{#1}}
\DeclareMathOperator{\supp}{supp}
\DeclareMathOperator{\Ima}{Im}
\DeclareMathOperator{\Rea}{Re}

\numberwithin{equation}{section}
\swapnumbers
\newtheorem{theorem}{Theorem}[section]
\newtheorem{lemma}[theorem]{Lemma}
\newtheorem{corollary}[theorem]{Corollary}
\newtheorem{proposition}[theorem]{Proposition}
\theoremstyle{definition}
\newtheorem{Definition}[theorem]{Definition}
\newtheorem{remark}[theorem]{Remark}
\newtheorem{example}[theorem]{Example}

\begin{document}
\thispagestyle{empty}
\title[Schr\"{o}dinger equation on the tadpole graph]{Null-controllability of the Schr\"{o}dinger equation on the tadpole graph}

\author{Ka\"{\i}s Ammari}
\address{LR Analysis and Control of PDEs, LR22ES03, Department of Mathematics, Faculty of Sciences of
Monastir, University of Monastir, 5019 Monastir, Tunisia}
\email{kais.ammari@fsm.rnu.tn}

\author{Rachid Assel}
\address{LR Analysis and Control of PDEs, LR22ES03, Department of Mathematics, Faculty of Sciences of
Monastir, University of Monastir, 5019 Monastir, Tunisia}
\email{rachid.assel@fsm.rnu.tn}

\author{Mouez Dimassi}
\address{Universit\'e Bordeaux, CNRS, UMR 5251 IMB, 351, Cours de la Lib\'eration, 33405 Talence Cedex, France}
\email{mdimassi@u-bordeaux.fr}

\date{}

\begin{abstract}

We consider the Schr\"odinger group $e^{-it \frac{d^2}{dx^2}}$ on the tadpole graph ${\mathcal R}$
(a ring attached to a half-line), controlled through the Kirchhoff condition at the vertex by a
control $f$ subject to the hard constraint $|f|\le M$. Using the spectral representation of the
free Hamiltonian, whose spectrum consists of the absolutely continuous part $[0,+\infty)$ and of
embedded eigenvalues with eigenfunctions confined in the ring, we characterize the
boundary null-controllability of the system: an initial state can be steered to zero in time $T$ if and only if
its ring component is symmetric with respect to the midpoint of the ring and its (normalized)
spectral transform is, on $(0,+\infty)$, the Fourier--Laplace transform of a function supported in $[0,T]$
and bounded by $M$. In that case the control is unique and we give it explicitly. We also prove that no nonzero
initial state whose restriction to the half-line has bounded support can be driven to zero in finite time,
even by an arbitrary control in $L^2(0,T)$, and that the states which are null-controllable at some time form a dense subset of first
Baire category of the absolutely continuous subspace of the free Hamiltonian. As further consequences,
approximate and exact null-controllability coincide under the constraint, null-controllability is equivalent
to an $L^1$-observability inequality for the free Schr\"odinger group, while the classical $L^2$
exact observability inequality fails.
\end{abstract}


\maketitle

\section{Introduction} \label{formulare}

\begin{figure}[ht]
\centering
\begin{tikzpicture}[scale=1,
  mid/.style={postaction={decorate},decoration={markings,mark=at position .55 with {\arrow{Stealth}}}}]
  \draw[mid] (0,0) -- (6,0);
  \draw (-1,0) circle (1);
  \draw[-{Stealth}] (-1,1) arc (90:91:1);
  \draw[-{Stealth}] (-1,-1) arc (270:271:1);
  \fill (0,0) circle (1.6pt);
  \node[below right] at (0,0) {$O$};
  \node at (-2.4,1.2) {$R_2$};
  \draw[-{Stealth}] (-2.3,0.95) to[bend right=20] (-1.95,0.25);
  \node at (6.3,0.6) {$R_1$};
  \draw[-{Stealth}] (6.1,0.45) to[bend right=20] (5.3,0.1);
  \node at (2.2,1.25) {\small Controlled Kirchhoff law};
  \draw[-{Stealth}] (1.4,1.05) to[bend right=25] (0.12,0.15);
\end{tikzpicture}
\caption{The tadpole graph $\mathcal R$: the ring $R_2$ of length $L$ and the half-line $R_1$ meet at the vertex $O$, where the control acts.}\label{fig1}
\end{figure}
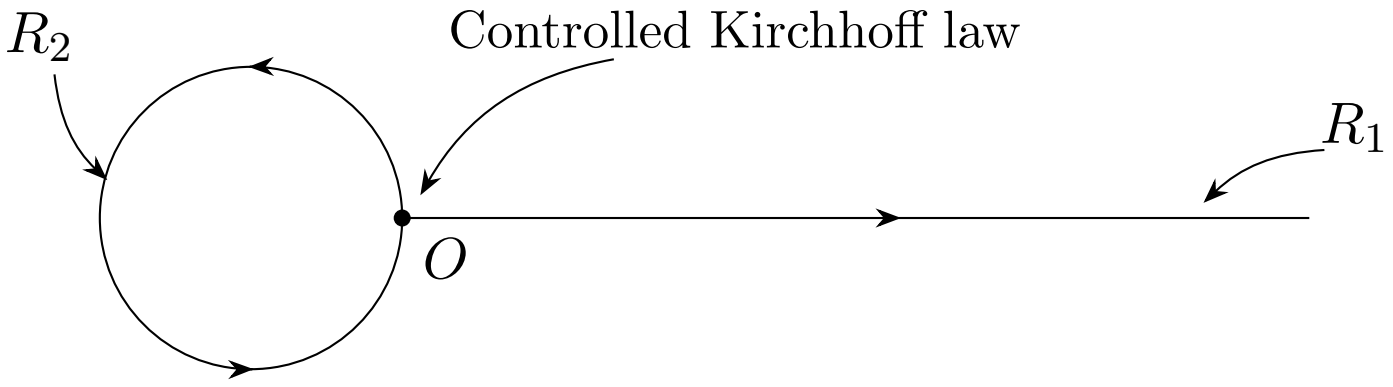

In this paper we study the boundary null-controllability of the Schr\"odinger equation on the tadpole graph $\mathcal R$, which consists
of a ring attached to a half-line at a single vertex (see Figure~\ref{fig1}). The control acts at the junction through the Kirchhoff
condition and is subject to a prescribed amplitude bound $|f|\le M$. Our purpose is to determine exactly which initial states can be
driven to zero in a given time $T$ under this constraint, to identify the corresponding controls, and to describe the dual observability
properties of the free Schr\"odinger group observed at the vertex.

\smallskip
\noindent\emph{Control on networks and on unbounded domains.}
Control and observation problems for partial differential equations on networks have been extensively investigated, particularly for
wave and beam equations \cite{lagnese,dagerzuazua}. We refer to \cite{berkolaiko} for the spectral theory of quantum graphs and to
\cite{tucsnakweiss} for the abstract framework of admissible control and observation operators. On the tadpole graph itself, dispersive
estimates for the linear Schr\"odinger equation were obtained in \cite{amamnic}, standing waves of the nonlinear Schr\"odinger equation were
studied in \cite{cacc,nojaetall:15}, and the controllability of the bilinear Schr\"odinger equation on infinite graphs, including infinite
tadpole graphs, was considered in \cite{ammariduca}. For the Schr\"odinger equation on bounded domains, exact controllability holds under
geometric conditions \cite{lebeau}, and can also be obtained by multiplier techniques \cite{machtyngier}. On unbounded domains, however,
the continuous spectrum and the dispersion of the solutions create an additional obstruction: part of the energy escapes to infinity and
never returns to the control region. For the heat equation on the half-line, the lack of null-controllability was established by Micu and
Zuazua \cite{micuzuazua}; see also \cite{kalimerisozsari} for an elementary proof based on the unified transform method, and
\cite{dardeervedoza} for backward uniqueness results relying, as in the present paper, on the Phragm\'en--Lindel\"of principle.
For dispersive equations, \"Ozsar{\i} and Kalimeris \cite{ozsari} proved that the Schr\"odinger and biharmonic Schr\"odinger equations
are not exactly boundary controllable on the half-line, by showing that the associated adjoint problems are not observable. Their analysis treats,
for the classical Schr\"odinger equation, a Dirichlet control in $L^2(0,T)$ and states in $H^{-1}(\mathbb R_+)$.

\smallskip
\noindent\emph{Controls with a prescribed amplitude bound.}
A related line of research concerns boundary controls subject to a hard amplitude bound. Fardigola \cite{fardig} studied null-controllability
and approximate null-controllability for the string equation on a half-axis under such a constraint; Fardigola and Khalina studied the
corresponding problems for the heat equation on a half-axis, with bounded Dirichlet controls \cite{fardkhal2019} and bounded Neumann
controls \cite{fardkhal}. More generally, constraints on the control or on the state may create genuinely new phenomena, such as a positive minimal
controllability time for the heat equation under unilateral constraints \cite{loheactrelatzuazua}. These works show that, under a
constraint, the relevant question is not whether \emph{every} state is controllable, but which states are, and with which controls.
For the string equation, whose solutions propagate with unit speed, the answer is expressed through support conditions \cite{fardig}; for
the heat equation it is expressed through moment problems \cite{fardkhal2019}. For the Schr\"odinger equation, whose speed of propagation
is infinite, neither description is adequate, and the question involves the interaction between the dispersion relation $\lambda=k^2$
and the analyticity properties imposed on the control by the finiteness of the control interval.

\smallskip
\noindent\emph{The tadpole graph.}
The tadpole graph is the simplest network combining a compact and a noncompact part, and it allows this interaction to be analysed
explicitly. Its ring supports embedded eigenvalues whose eigenfunctions vanish at the vertex; these modes are invisible to the control.
The half-line, in turn, gives rise to an absolutely continuous spectral component, whose generalized eigenfunctions are explicit and whose
value at the vertex vanishes exactly at the wave numbers $k=(2n+1)\pi/L$. Starting from the resolvent computed in \cite{amamnic}, we
construct a spectral representation of the free Hamiltonian that accounts for both components, and we express the null-controllability
problem as an identity between the spectral transform of the initial state and the temporal Fourier--Laplace transform of the control,
evaluated along the parabola $\lambda=k^2$.

\smallskip
\noindent\emph{Main contributions.} Our results can be summarized as follows.
\begin{itemize}
\item We derive a spectral representation of the free Hamiltonian $H$: a Plancherel formula, a unitary transform diagonalizing $H$ on its
absolutely continuous subspace, and the absence of singular continuous spectrum (Theorem \ref{spectralrep}).
\item We characterize the null-controllable states at time $T$ under the constraint $|f|\le M$ by a symmetry condition on the ring and
a Paley--Wiener-type condition on the spectral transform; in that case the control is unique and given by an explicit formula
(Theorem \ref{mainresult1}).
\item We show that no nonzero state whose half-line component has bounded support is null-controllable, even with unconstrained
controls in $L^2(0,T)$ (Theorem \ref{localized-obstruction}). This is in sharp contrast with the string equation \cite{fardig}.
\item We describe the structure of the set of null-controllable states: it is compact with empty interior, approximate and exact
null-controllability coincide under a fixed bound, and the states that are null-controllable at some time form a dense subset of first
Baire category of $\Hac$ (Corollary \ref{maincorollary}).
\item By duality, null-controllability is equivalent to an $L^1$-observability inequality for the free Schr\"odinger group observed at the
vertex; unique continuation holds, while exact $L^2$-observability fails (Theorems \ref{L1obs}, \ref{uniquecont} and \ref{noexactobs}).
\end{itemize}
The proofs rely on the explicit spectral analysis of $H$ and on classical tools of complex analysis: the Paley--Wiener theorem, the
Phragm\'en--Lindel\"of principle and the boundary uniqueness of Hardy space functions.

\medskip

Before a precise statement of our main results,
let us introduce some notation which will be used throughout the
rest of the paper.

Let $R_i,i=1,2,$ be two disjoint sets
identified with a closed path of measure equal to $L > 0$ for $R_2$ and with $(0,+\infty)$
for $R_1$, see Figure \ref{fig1}. We set ${\mathcal R} := \ds \cup_{k=1}^2
\overline{R}_k$. We denote by $f = (f_k)_{k=1,2} =
(f_1,f_2)$ the functions on ${\mathcal R}$ taking their values in
$\CC$ and let $f_k$ be the restriction of $f$ to $R_k$. The ring $R_2$ is parametrized by $x\in(0,L)$,
its two ends $x=0$ and $x=L$ being glued to the end $x=0$ of $R_1$; this common point is the vertex $O$.

Define the Hilbert space
$$
\mathcal{H} := \ds \oplus_{k=1}^2 L^2(R_k) = L^2 (\mathcal{R})
$$
with inner product
$$((u_k),(v_k))_{\mathcal H} = \ds \sum_{k=1}^2
(u_k,v_k)_{L^2(R_k)}$$
(linear in the first argument) and introduce the following transmission
conditions (see \cite{kost,amamnic}):
\be
\label{t0}
(u_k)_{k=1,2} \in \ds \oplus_{k=1}^2
C(\overline{R_k}) \; \hbox{satisfies} \; u_1(0) = u_2(0)=u_2(L),
\ee
\be
\label{t1}
(u_k)_{k=1,2} \in \ds \oplus_{k=1}^2
C^1(\overline{R_k}) \; \hbox{satisfies} \; \ds \sum_{k=1}^2
\frac{du_k}{dx}(0^+) - \frac{du_2}{dx}(L^-)= 0.
\ee
For a function $u$ satisfying \eqref{t0} we write $u(O):=u_1(0)=u_2(0)=u_2(L)$.

Let $H : {\mathcal D}(H) \subset {\mathcal H} \rightarrow {\mathcal H}$ be the linear operator on
${\mathcal H}$ defined by
$$
{\mathcal D}(H) = \left\{(u_k)_{k=1,2} \in \oplus_{k=1}^2 H^2(R_k); \, (u_k)_{k=1,2} \;
\hbox{satisfies} \; \rfb{t0},\rfb{t1} \right\},
$$
$$
H (u_k)_{k=1,2} = (H_{k} u_k)_{k=1,2} = \left(- \frac{d^2 u_k}{dx^2} \right)_{k=1,2} = - \Delta_{{\mathcal R}}(u_k)_{k=1,2}.
$$
The operator $H$ is self-adjoint and nonnegative (its quadratic form is $\int_{\mathcal R}|u'|^2\,dx$), see \cite{kost,amamnic}, so that
$iH$ generates a unitary group on $\mathcal{H}$, denoted by $(e^{itH})_{t \in \mathbb{R}}$.

We consider the controlled Schr\"odinger equation on the tadpole graph:
\begin{equation}
\left\{
\begin{array}{l}
u^\prime (x,t) = iH u(x,t), \, (x,t) \in \mathcal{R} \times (0,T),\\
u_1(0,t) = u_2(0,t)=u_2(L,t), \, t \in (0,T), \\
\ds \sum_{k=1}^2
\frac{du_k}{dx}(0^+,t) - \frac{du_2}{dx}(L^-,t)= f(t), \, t \in (0,T),\\
u(x,0)= u_{0}(x), \, x \in \mathcal{R},
\end{array}
\right.
\label{pbfirstorderch}
\end{equation}
where $T > 0$, $M>0$ and the control $f$ belongs to
$$
\mathcal{H}^M_T := \left\{g \in L^\infty(0,T); \, |g(t)| \leq M \;\hbox{a.e. on } (0,T) \right\}.
$$
In the first line of \eqref{pbfirstorderch}, $iH$ stands for the differential expression $-i\frac{d^2}{dx^2}$ on each edge;
the Kirchhoff law at the vertex is no longer homogeneous, and the system is understood in the weak sense of
Definition \ref{defweak} below. We prove in Proposition \ref{wellposed} that, for all $u_0 \in \mathcal{H}$
and $f \in L^2(0,T)$, system \eqref{pbfirstorderch} admits a unique weak solution $u\in C([0,T];\mathcal{H})$.

For given $T >0$ and $u_0 \in \mathcal{H}$, denote by $\mathcal{R}_T^M (u_0)$ the set of the states $u(\cdot,T) \in \mathcal{H}$,
where $u$ is the solution of \eqref{pbfirstorderch} associated with some control $f \in \mathcal{H}^M_T$.
A state $u_0 \in \mathcal{H}$ is called null-controllable at a given time $T > 0$ if $0 \in \mathcal{R}_T^M(u_0)$,
and approximately null-controllable at a given time $T > 0$ if $0$ belongs to the closure of $\mathcal{R}_T^M(u_0)$ in $\mathcal{H}$.

\subsection*{Spectral notation}
For $k\in\NN^*$ set $\lambda_k:=k\pi/L$. By Lemma \ref{lemma1} below, the eigenvalues of $H$ are the numbers
$\lambda_{2k}^2=4k^2\pi^2/L^2$, $k\in\NN^*$, with normalized eigenfunctions $\varphi^{(2k)}$ given by
$\varphi^{(2k)}_1=0$ and $\varphi^{(2k)}_2(x)=\sqrt{2/L}\,\sin(\lambda_{2k}x)$. They vanish at the vertex. We denote by
$\Hpp$ the closed subspace spanned by the $\varphi^{(2k)}$, by $P_{pp}$ the orthogonal projection onto $\Hpp$,
and we set $\Hac:=\Hpp^\perp$ and $P_{ac}:=I-P_{pp}$. Explicitly (see \eqref{Pppexplicit}),
\begin{gather}\label{Hppexplicit}
\Hpp=\{u\in\mathcal H;\ u_1=0,\ u_2(L-x)=-u_2(x)\ \hbox{for a.e. } x\in(0,L)\},\\
\Hac=\{u\in\mathcal H;\ u_2(L-x)=u_2(x)\ \hbox{for a.e. } x\in(0,L)\}.\nonumber
\end{gather}
By Theorem \ref{spectralrep} below, $\Hac$ is exactly the absolutely continuous subspace of $H$, which justifies the notation.
For $k>0$, let $\psi(\cdot,k)$ be the generalized eigenfunction of $H$ (i.e. $-\psi''=k^2\psi$ on each edge,
with \eqref{t0}--\eqref{t1}) given by
\be\label{geneigen}
\psi_1(x,k)=e^{-ikx}+S(k)\,e^{ikx},\ x\in R_1,\qquad \psi_2(x,k)=A(k)\cos\big(k(x-\tfrac L2)\big),\ x\in R_2,
\ee
where
\be\label{SA}
S(k)=\frac{3e^{ikL}-1}{3-e^{ikL}},\qquad A(k)=\frac{4e^{ikL/2}}{3-e^{ikL}},\qquad
\psi(O,k)=1+S(k)=\frac{2(1+e^{ikL})}{3-e^{ikL}}.
\ee
Note that $|S(k)|=1$, $|A(k)|\le2$, $|\psi(O,k)|\le 2$, and $\psi(O,k)=0$ if and only if $k\in\{(2n+1)\pi/L;\ n\in\NN\}$
(see \eqref{cs} below).
For $u\in\mathcal H$ such that $u_1$ has bounded support we define the spectral transform
\begin{multline}\label{spectraltransform}
(\FF u)(k)=\int_{\mathcal R} u(x)\,\conj{\psi(x,k)}\,dx\\
=\int_0^{+\infty}u_1(x)\conj{\psi_1(x,k)}\,dx+\int_0^L u_2(x)\conj{\psi_2(x,k)}\,dx,\qquad k>0.
\end{multline}
By Theorem \ref{spectralrep}, $\FF$ extends to a unitary operator from $\Hac$ onto $\Ltwok:=L^2\big((0,+\infty),\frac{dk}{2\pi}\big)$,
vanishing on $\Hpp$, and diagonalizing $H$. Finally, for $f\in L^1(0,T)$ (extended by zero outside $(0,T)$) we use the Fourier--Laplace transform
\be\label{FourierLaplace}
\widehat f(\lambda)=\int_0^T f(s)\,e^{-is\lambda}\,ds,\qquad \lambda\in\CC,
\ee
which is an entire function of $\lambda$.

\subsection*{Main results}
As recalled above, for the string equation on a half-axis null-controllability in time $T$ is closely related to support conditions
of the type $\supp u_0\subset[0,T]$ \cite{fardig}. For the Schr\"odinger equation such a support condition \emph{never} allows the
null-controllability of a nonzero state (Theorem \ref{localized-obstruction}), and our main result is the following characterization.

\begin{theorem} \label{mainresult1}
Let $T>0$, $M>0$ and $u_0 \in \mathcal{H}$. The state $u_0$ is null-controllable at time $T$ if and only if the three
following conditions hold:
\begin{enumerate}
\item[(C1)] the ring component of $u_0$ is symmetric with respect to the midpoint of the ring:
\be
\label{condC1}
u_{0,2}(L-x)=u_{0,2}(x)\quad\hbox{for a.e. } x\in(0,L),
\ee
equivalently $P_{pp}u_0=0$, or $\int_0^L u_{0,2}(x)\sin(\lambda_{2k}x)\,dx=0$ for all $k\in\NN^*$;
\item[(C2)] the function
\be
\label{condC2}
G_{u_0}(\lambda):=\frac{i}{2}\,\frac{3-e^{-i\sqrt\lambda L}}{1+e^{-i\sqrt\lambda L}}\,(\FF u_0)(\sqrt\lambda),\qquad \lambda>0,
\ee
coincides a.e. on $(0,+\infty)$ with the restriction of an entire function $E_{u_0}$ such that
$E_{u_0}|_{\RR}\in L^2(\RR)$ and, for some $C>0$,
\be\label{growth}
|E_{u_0}(\lambda)|\le C\,e^{T\max(\Ima\lambda,0)},\qquad \lambda\in\CC;
\ee
\item[(C3)] the function
\be\label{explicitcontrol}
f_{u_0}(t):=\frac{1}{2\pi}\int_{\RR}E_{u_0}(\lambda)\,e^{it\lambda}\,d\lambda
\ee
(the integral being understood in the $L^2$ sense of Plancherel's theorem) satisfies $|f_{u_0}(t)|\le M$ for a.e. $t\in(0,T)$.
\end{enumerate}
The entire function $E_{u_0}$ in (C2) is unique when it exists, so that $f_{u_0}$ is well defined.
In that case $f_{u_0}$ vanishes outside $[0,T]$, it drives $u_0$ to $0$ at time $T$, and it is the \emph{unique} control in $L^2(0,T)$
with this property.
\end{theorem}

Theorem \ref{mainresult1} provides a complete characterization of the null-controllable states under a prescribed amplitude bound
and determines the control explicitly. Our second main result shows that null-controllable states can never be spatially localized
on the half-line, even when the amplitude constraint is removed.

\begin{theorem}[Obstruction for spatially localized data]
\label{localized-obstruction}
Let $u_0\in\mathcal H$, and assume that there exists $a>0$ such that
$u_{0,1}(x)=0$ for almost every $x>a$. If, for some $T>0$ and some
$f\in L^2(0,T)$, the corresponding solution of \eqref{pbfirstorderch} satisfies $u(T)=0$,
then $u_0=0$ and $f=0$.
\end{theorem}

Thus every nonzero null-controllable state has a half-line component
with unbounded essential support. In particular, the symmetry condition (C1)
on the ring component, although necessary, is far from sufficient for
null-controllability: for instance, the state $u_0=(0,\mathbf 1_{(0,L)})$ satisfies (C1) but is not null-controllable.

The proof relies on the relation between spatial localization and
analytic growth in the spectral variable. Bounded support of the
half-line component yields an entire function of exponential type
in the wave number $k$. Through the Schr\"odinger dispersion relation
$\lambda=k^2$, the null-controllability identity forces the
Fourier--Laplace transform of the control to have growth of order
at most $1/2$ in $\lambda$. The Phragm\'en--Lindel\"of principle, combined with
the bounds resulting from its temporal support, then forces this
transform to vanish identically.

\begin{corollary}\label{maincorollary}
Let $T>0$ and $M>0$.
\begin{enumerate}
\item[(i)] (Ring modes are not controllable.) If $P_{pp}u_0\neq 0$, then $u_0$ is neither null-controllable nor
approximately null-controllable at any time $T$, for any $M$, and even with controls in $L^2(0,T)$.
\item[(ii)] (Approximate versus exact.) The state $u_0$ is approximately null-controllable at time $T$ if and only if it is null-controllable at time $T$.
The set $\mathcal N_T^M$ of null-controllable states is a compact convex balanced subset of $\Hac$ with empty interior, and
$\bigcup_{M>0}\mathcal N_T^M$ is dense in $\Hac$. Consequently, for $u_0\in\mathcal H$ and every $\eps>0$ there exist $M>0$ and
$f\in\mathcal H_T^M$ with $\|u(T)\|_{\mathcal H}<\eps$ if and only if $P_{pp}u_0=0$.
\item[(iii)] (Genericity of non-controllable states.) The set $\mathcal N$ of states that are null-controllable at some time $T>0$
by some control $f\in L^2(0,T)$ is a dense linear subspace of $\Hac$ of first Baire category. In particular, the set of states of $\Hac$
that are not null-controllable at any time, even with unbounded controls in $L^2$, is residual in $\Hac$.
\end{enumerate}
\end{corollary}

\begin{remark}\label{precision}
It is important to distinguish between a prescribed amplitude bound
and a bound that may vary with the approximation accuracy.
For fixed $T>0$ and $M>0$, approximate null-controllability with
controls satisfying $|f|\le M$ is equivalent to exact
null-controllability under the same constraint, since
$\mathcal N_T^M$ is compact and hence closed.
By contrast,
$\overline{\bigcup_{M>0}\mathcal N_T^M}=\Hac$, the closure being taken in $\mathcal H$.
Thus every state in $\Hac$ can be driven arbitrarily
close to zero by bounded controls, but the amplitude bound
then depends on the desired accuracy;
this density statement does not assert approximate
null-controllability under a single prescribed bound.
\end{remark}

The dual counterpart of Theorem \ref{mainresult1} is an observability property of the free Schr\"odinger group.
Let $\Gamma_T\varphi(s):=(e^{isH}\varphi)(O)$, $s\in(0,T)$, be the trace at the vertex of the free solution with initial data $\varphi$
(defined first for $\varphi\in\D(H)$ and then extended by continuity, see Proposition \ref{obsadmissible}).
We prove (Theorem \ref{L1obs}) that $u_0$ is null-controllable at time $T$ with $|f|\le M$ if and only if
\be\label{L1obsintro}
|(u_0,\varphi)_{\mathcal H}|\le M\int_0^T|(e^{isH}\varphi)(O)|\,ds\qquad\hbox{for all }\varphi\in\mathcal H,
\ee
that the unique continuation property $\Gamma_T\varphi=0\Rightarrow\varphi\in\Hpp$ holds (Theorem \ref{uniquecont}), but that the
exact observability inequality $\|P_{ac}\varphi\|_{\mathcal H}\le C\|\Gamma_T\varphi\|_{L^2(0,T)}$ fails, and a fortiori so does the
stronger inequality $\|P_{ac}\varphi\|_{\mathcal H}\le C\|\Gamma_T\varphi\|_{L^1(0,T)}$ (Theorem \ref{noexactobs}).
This is in agreement with the lack of exact boundary controllability of the Schr\"odinger equation
on the half-line \cite{ozsari}, and with the lack of null-controllability of the heat equation on the half-line
\cite{micuzuazua,fardkhal}.

The paper is organized as follows. Section \ref{secspec} recalls the spectral analysis of $H$ and establishes its spectral representation.
In Section \ref{sec1}, using this Fourier approach, we prove the well-posedness of \eqref{pbfirstorderch}, Theorems \ref{mainresult1}
and \ref{localized-obstruction} and Corollary \ref{maincorollary}. In Section \ref{sec2} we derive the corresponding observability results.

\section{Spectral analysis of $H$} \label{secspec}

\begin{lemma} \label{lemma1}
The eigenvalues of $H$ are the numbers $\lambda_{2k}^2=\frac{4 k^2\pi^2}{L^2}$, $k\in \NN^*$. Each of them is simple, with normalized
eigenvector $\varphi^{(2k)}$ given by $\varphi^{(2k)}_1=0$ and $\varphi^{(2k)}_2(x)=\sqrt{2/L}\,\sin (\lambda_{2k} x)$. Moreover
\be\label{Pppexplicit}
(P_{pp}f)_1=0,\qquad (P_{pp}f)_2(x)=\frac{f_2(x)-f_2(L-x)}{2},\qquad f\in\mathcal H,
\ee
so that \eqref{Hppexplicit} holds.
\end{lemma}

\begin{proof}
Let $Hu=\mu u$, $u\in\D(H)\setminus\{0\}$. Since $(Hu,u)_{\mathcal H}=\int_{\mathcal R}|u'|^2\,dx$, we have $\mu\ge0$, and $\mu=0$ would force $u$ to be
constant, hence zero since $u_1\in L^2(R_1)$. Let $\mu=k^2$, $k>0$. The only solution of $-u_1''=k^2u_1$ in $L^2(0,+\infty)$ is $u_1=0$. Then
$u_2(0)=u_2(L)=0$, so $u_2=\alpha\sin(kx)$ with $\sin(kL)=0$, i.e. $k=\lambda_n$, and \eqref{t1} gives $\alpha k(1-\cos(n\pi))=0$, i.e. $n$ is even.
Finally, $\{\sqrt{2/L}\sin(\lambda_\ell x)\}_{\ell\in\NN^*}$ is an orthonormal basis of $L^2(0,L)$ and $\sin(\lambda_\ell(L-x))=(-1)^{\ell+1}\sin(\lambda_\ell x)$,
so the closed span of the $\varphi^{(2k)}_2$ is the space of functions on $(0,L)$ which are antisymmetric with respect to $L/2$; this gives \eqref{Pppexplicit}.
\end{proof}

The eigenvalues are embedded in the continuous spectrum $[0,+\infty)$ and the eigenfunctions are confined in the ring
(see also \cite{cacc,nojaetall:15}). In the sequel we often use the notation
\be\label{cs}
c(k):=\cos\frac{kL}2,\quad s(k):=\sin\frac{kL}2,\qquad 3-e^{ikL}=2e^{ikL/2}\big(c(k)-2is(k)\big),
\ee
so that, for $k>0$,
$$
S(k)=\frac{c+2is}{c-2is},\qquad A(k)=\frac{2}{c-2is},\qquad \psi(O,k)=\frac{2c}{c-2is},
$$
and $|c-2is|^2=c^2+4s^2\ge1$. One checks directly from these formulas that $\psi(\cdot,k)$ satisfies \eqref{t0}--\eqref{t1}.
The absolutely continuous part of $H$ is diagonalized by the transform $\FF$ defined in \eqref{spectraltransform}.

\begin{theorem}\label{spectralrep}
\begin{enumerate}
\item[(a)] For every $u\in\mathcal H$ such that $u_1$ has bounded support, $\FF u$ is continuous on $(0,+\infty)$ and
\be\label{Plancherel}
\|u-P_{pp}u\|_{\mathcal H}^2=\frac{1}{2\pi}\int_0^{+\infty}|(\FF u)(k)|^2\,dk .
\ee
\item[(b)] $\FF$ extends to a bounded operator from $\mathcal H$ to $\Ltwok$ which vanishes on $\Hpp$ and is unitary from $\Hac$ onto $\Ltwok$.
In particular $H$ has no singular continuous spectrum and $\Hac$ is its absolutely continuous subspace.
\item[(c)] For every bounded Borel function $h$ on $[0,+\infty)$ and $u\in\mathcal H$, $\FF\big(h(H)u\big)(k)=h(k^2)(\FF u)(k)$ for a.e. $k>0$.
In particular $\FF(e^{itH}u)(k)=e^{itk^2}(\FF u)(k)$, and $u\in\D(H)$ implies $(1+k^2)\FF u\in L^2(0,+\infty)$ with $\FF(Hu)=k^2\FF u$.
\item[(d)] If $g\in \Ltwok$ has compact support in $(0,+\infty)$, then for a.e. $x\in\mathcal R$
\be\label{inverse}
(\FF^{-1}g)(x)=\frac1{2\pi}\int_0^{+\infty}g(k)\,\psi(x,k)\,dk .
\ee
Moreover, for every $u\in\D(H)$,
\be\label{traceformula}
u(O)=\frac1{2\pi}\int_0^{+\infty}(\FF u)(k)\,\psi(O,k)\,dk,
\ee
the integral being absolutely convergent.
\end{enumerate}
\end{theorem}

\begin{proof}
\emph{(a)} For $\Ima z>0$, the resolvent $(H-z^2)^{-1}$ is an integral operator whose kernel $K(x,y,z^2)$ is computed explicitly in
\cite[Theorem 2.1]{amamnic}. For $x,y\in R_1$ it reads\footnote{With the normalization $\frac{i}{2z}$ of the free resolvent kernel
$\frac{i}{2z}e^{iz|x-y|}$ of $-\frac{d^2}{dx^2}$ on $\RR$.}
\be\label{kernel11}
K(x,y,z^2)=\frac{i}{2z}\Big(e^{iz|x-y|}+S(z)\,e^{iz(x+y)}\Big),\qquad S(z)=\frac{3e^{izL}-1}{3-e^{izL}} .
\ee
Moreover $K=K_c+K_p$ \cite[Theorem 2.4]{amamnic}, where $K_p$ vanishes unless $x,y\in R_2$ and is, as a function of $z$, even and meromorphic in
$\CC$ with poles at $\pm\lambda_{2k}$, while $K_c$ extends continuously to $\{\Ima z\ge0\}\setminus\{0\}$. Let $\mathcal H_c$ be the set of
$u\in\mathcal H$ such that $u_1$ has bounded support, $u,v\in\mathcal H_c$, and $0<a<b$, $a,b$ not eigenvalues. Stone's formula, together with
dominated convergence for $K_c$ and the residue theorem for $K_p$ \cite[Theorem 2.5]{amamnic}, gives
\be\label{Stone}
(E((a,b))u,v)_{\mathcal H}=\sum_{a<\lambda_{2k}^2<b}(u,\varphi^{(2k)})\conj{(v,\varphi^{(2k)})}
+\int_{\sqrt a}^{\sqrt b}\!\int_{\mathcal R}\!\int_{\mathcal R}\frac{J_k(x,y)}{\pi i}\,u(y)\conj{v(x)}\,dy\,dx\,k\,dk,
\ee
where $E$ is the spectral measure of $H$ and $J_k(x,y):=K_c(x,y,(k+i0)^2)-K_c(x,y,(-k+i0)^2)$ (note that $z=\pm k+i0$ corresponds to $\lambda\pm i0$, $\lambda=k^2$,
and that $d\lambda=2k\,dk$).
We claim that
\be\label{jump}
J_k(x,y)=\frac{i}{2k}\,\psi(x,k)\,\conj{\psi(y,k)},\qquad x,y\in\mathcal R,\ k>0 .
\ee
By continuity it suffices to take $k\notin\{\lambda_n\}_{n\ge1}$; then $K_p$ is finite and even at $z=\pm k$, so $J_k$ is also the jump of $K$.

Let $V_k$ be the space of functions $w$ satisfying $-w''=k^2w$ on each edge, \eqref{t0}--\eqref{t1}, and bounded on $R_1$. Then
$V_k=\CC\,\psi(\cdot,k)$: write $w_2=w^s+w^a$ (symmetric and antisymmetric parts with respect to $L/2$); $w_2(0)=w_2(L)$ gives $w^a(0)=0$, and
$w^a$ does not contribute to \eqref{t1}, so $w^a=\alpha\sin(k(x-\frac L2))$ with $\alpha\sin\frac{kL}2=0$, i.e. $w^a=0$; writing
$w_1=ae^{-ikx}+be^{ikx}$, $w^s=\beta\cos(k(x-\frac L2))$, conditions \eqref{t0}--\eqref{t1} become $a+b=\beta\cos\frac{kL}2$ and
$i(b-a)+2\beta\sin\frac{kL}2=0$, and $a=0$ forces $\beta(i\cos\frac{kL}2+2\sin\frac{kL}2)=0$, hence $w=0$. So $\dim V_k\le1$, and $\psi(\cdot,k)\in V_k$.

For fixed $y$, $K(\cdot,y,z^2)$ satisfies \eqref{t0}--\eqref{t1} and $-K''-z^2K=\delta_y$, the jump of $\partial_xK$ at $x=y$ being $-1$ for all $z$;
hence $J_k(\cdot,y)\in V_k$ and $J_k(x,y)=c(y)\psi(x,k)$. Since $H$ commutes with complex conjugation, $K(x,y,z^2)=K(y,x,z^2)$, so $J_k$ is symmetric; since $V_k$ is invariant under
conjugation, $\conj{\psi(\cdot,k)}=\epsilon\,\psi(\cdot,k)$ with $|\epsilon|=1$. Therefore $J_k(x,y)=\beta_k\,\psi(x,k)\conj{\psi(y,k)}$ for a constant
$\beta_k$. Finally, for $x,y\in R_1$, \eqref{kernel11}, $S(-k)=\conj{S(k)}$ and $|S(k)|=1$ give
$J_k(x,y)=\frac{i}{2k}\big(2\cos(k(x-y))+S(k)e^{ik(x+y)}+\conj{S(k)}e^{-ik(x+y)}\big)=\frac{i}{2k}\psi_1(x,k)\conj{\psi_1(y,k)}$, so $\beta_k=\frac{i}{2k}$.

Inserting \eqref{jump} in \eqref{Stone}, the last term becomes $\frac1{2\pi}\int_{\sqrt a}^{\sqrt b}(\FF u)(k)\conj{(\FF v)(k)}\,dk$. Letting $a\to0$,
$b\to+\infty$ and using $E(\{0\})=0$ (Lemma \ref{lemma1}), we obtain \eqref{Plancherel}.

\emph{(b), (c)} Since $\psi_2(\cdot,k)$ is symmetric with respect to $L/2$ and $\varphi^{(2k)}_2$ is antisymmetric, $\FF$ vanishes on $\Hpp\cap\mathcal H_c$;
by (a) it is isometric on $P_{ac}(\mathcal H_c)$, which is dense in $\Hac$, hence extends to an isometry $\FF:\Hac\to\Ltwok$, and we set $\FF=0$ on $\Hpp$.
By polarization, $(E(\Delta)P_{ac}u,v)=\frac1{2\pi}\int_{\{k^2\in\Delta\}}\FF u\,\conj{\FF v}\,dk$ for every Borel set $\Delta\subset(0,+\infty)$ and all
$u,v\in\mathcal H$. Expanding $\|\FF E(\Delta)P_{ac}u-\mathbf 1_\Delta(k^2)\FF u\|^2_{\Ltwok}$ with this identity, one finds $0$; thus
$\FF E(\Delta)P_{ac}=\mathbf 1_\Delta(k^2)\FF$, and (c) follows by approximating $h$ by simple functions. Consequently the range of $\FF$ is a closed
subspace of $\Ltwok$ invariant under multiplication by all bounded Borel functions, hence of the form $L^2(\Omega)$ for a Borel set $\Omega\subset(0,+\infty)$.
For $u^{(a)}:=(\mathbf 1_{(0,a)},0)$ we have
$(\FF u^{(a)})(k)=\frac{e^{ika}-1}{ik}+\conj{S(k)}\,\frac{1-e^{-ika}}{ik}$; for fixed $k$ this is a nonzero analytic function of $a$, which vanishes only
for $a$ in a discrete set, so by Fubini's
theorem there is $a>0$ such that $\FF u^{(a)}\neq0$ a.e. on $(0,+\infty)$. Hence $\Omega$ has full measure and $\FF$ is onto.
Since $\FF$ is unitary from $\Hac$ onto $\Ltwok$ and transforms $H$ into multiplication by $k^2$, the spectral measures of $H$ restricted to $\Hac$
are absolutely continuous; this proves the last assertion of (b).

\emph{(d)} For $g$ with compact support in $(0,+\infty)$ and $v\in\mathcal H_c$, Fubini's theorem gives
$(\FF^{-1}g,v)_{\mathcal H}=\frac1{2\pi}\int g\,\conj{\FF v}\,dk=\int_{\mathcal R}\Big(\frac1{2\pi}\int g(k)\psi(x,k)dk\Big)\conj{v(x)}dx$, which is \eqref{inverse}.
Let $W=\{\FF^{-1}g;\ g\in C_c(0,+\infty)\}$. By (c), $W\subset\D(H)\cap\Hac$ is dense in $\Hac$ and invariant under $e^{itH}$; hence it is a core for
the restriction of $H$ to $\Hac$ \cite[Proposition II.1.7]{engelnagel}. For $u\in W$, \eqref{inverse} is a continuous function on each edge and
\eqref{traceformula} holds. Both sides of \eqref{traceformula} are continuous on $\D(H)$ for the graph norm (by Sobolev's embedding, and by
$\int_0^{+\infty}|\FF u|\,dk\le\|(1+k^2)\FF u\|_{L^2}\|(1+k^2)^{-1}\|_{L^2}$), so \eqref{traceformula} holds on $\D(H)\cap\Hac$. Finally, if $u\in\D(H)$,
then $P_{pp}u\in\D(H)$ and $(P_{pp}u)(O)=0$, because the series defining $P_{pp}u$ converges in $\D(H)$ (since $\sum_k\lambda_{2k}^4|(u,\varphi^{(2k)})|^2=\|P_{pp}Hu\|^2$)
and each $\varphi^{(2k)}$ vanishes at $O$; as $\FF u=\FF P_{ac}u$, \eqref{traceformula} holds for $u$.
\end{proof}
\section{Null-controllability of the Schr\"odinger system} \label{sec1}

\subsection*{Well-posedness}
Let $u=(u_1,u_2)\in \oplus_{k=1}^2H^2(R_k)$ satisfy the continuity condition \eqref{t0} (but not necessarily \eqref{t1}) and set
$\kappa(u):=u_1'(0^+)+u_2'(0^+)-u_2'(L^-)$. Two integrations by parts give, for every $\varphi\in\D(H)$,
\be\label{Green}
\Big(-\frac{d^2u}{dx^2},\varphi\Big)_{\mathcal H}=(u,H\varphi)_{\mathcal H}+\kappa(u)\,\conj{\varphi(O)} .
\ee
Hence, if $u$ is a smooth solution of \eqref{pbfirstorderch}, then $\kappa(u(t))=f(t)$ and
$\frac{d}{dt}(u(t),\varphi)_{\mathcal H}=i(u(t),H\varphi)_{\mathcal H}+if(t)\conj{\varphi(O)}$. This leads to the following definition.

\begin{Definition}\label{defweak}
Let $u_0\in\mathcal H$ and $f\in L^2(0,T)$. A weak solution of \eqref{pbfirstorderch} is a function $u\in C([0,T];\mathcal H)$ such that
$u(0)=u_0$ and, for every $\varphi\in\D(H)$ and every $t\in[0,T]$,
\be\label{weakform}
(u(t),\varphi)_{\mathcal H}=(u_0,\varphi)_{\mathcal H}+i\int_0^t\Big((u(s),H\varphi)_{\mathcal H}+f(s)\,\conj{\varphi(O)}\Big)\,ds .
\ee
\end{Definition}

Equivalently, introducing the control operator $B\in\mathcal L(\CC,\D(H)')$ defined by $\langle Bg,\varphi\rangle=g\,\conj{\varphi(O)}$,
i.e. $B^*\varphi=\varphi(O)$, system \eqref{pbfirstorderch} reads $u'=iHu+iBf$ in $\D(H)'$.

\begin{proposition}\label{wellposed}
For every $u_0\in\mathcal H$ and $f\in L^2(0,T)$, problem \eqref{pbfirstorderch} admits a unique weak solution $u$. It is given by
\be\label{solformula}
P_{pp}u(t)=e^{itH}P_{pp}u_0,\qquad
(\FF u(t))(k)=e^{itk^2}\Big[(\FF u_0)(k)+i\,\conj{\psi(O,k)}\int_0^t e^{-isk^2}f(s)\,ds\Big],\quad k>0,
\ee
and satisfies, for all $t\in[0,T]$,
\be\label{admissibility}
\|u(t)-e^{itH}u_0\|_{\mathcal H}^2\le\frac{2}{\pi}\,(t+\pi)\,\|f\|^2_{L^2(0,t)} .
\ee
\end{proposition}

\begin{proof}
\emph{Estimate.} Denote by $w(t)$ the element of $\Hac$ whose transform is $i\conj{\psi(O,k)}\int_0^te^{i(t-s)k^2}f(s)ds$ and set
$\widehat{f_t}(\lambda)=\int_0^te^{-is\lambda}f(s)\,ds$. Since $|\psi(O,k)|\le2$,
\begin{eqnarray*}
\|w(t)\|^2_{\mathcal H}&\le&\frac{4}{2\pi}\int_0^{+\infty}|\widehat{f_t}(k^2)|^2\,dk
\le\frac2\pi\Big(\int_0^1\|f\|_{L^1(0,t)}^2\,dk+\int_1^{+\infty}|\widehat{f_t}(\lambda)|^2\frac{d\lambda}{2\sqrt\lambda}\Big)\\
&\le&\frac2\pi\Big(t\,\|f\|^2_{L^2(0,t)}+\frac12\int_{\RR}|\widehat{f_t}(\lambda)|^2\,d\lambda\Big)=\frac2\pi\,(t+\pi)\,\|f\|^2_{L^2(0,t)},
\end{eqnarray*}
by Plancherel's theorem. Hence the right-hand side of \eqref{solformula} belongs to $\Ltwok$ and, by Theorem \ref{spectralrep},
\eqref{solformula} defines $u(t)=e^{itH}u_0+w(t)\in\mathcal H$, which satisfies \eqref{admissibility}.

\emph{Continuity.} Since $t\mapsto e^{itH}u_0$ is continuous, it suffices to show that $t\mapsto w(t)$ is continuous on $[0,T]$.
Let $0\le t<t+h\le T$. Splitting $\int_0^{t+h}=\int_0^t+\int_t^{t+h}$ in the definition of $\FF w(t+h)$, we get
\be\label{wsplit}
w(t+h)=e^{ihH}w(t)+r_{t,h},\qquad (\FF r_{t,h})(k)=i\,\conj{\psi(O,k)}\,e^{i(t+h)k^2}\int_0^{h}e^{-i(t+\sigma)k^2}f(t+\sigma)\,d\sigma .
\ee
Since $\big|\int_0^{h}e^{-i(t+\sigma)k^2}f(t+\sigma)\,d\sigma\big|=\big|\int_0^he^{-i\sigma k^2}f(t+\sigma)\,d\sigma\big|$, the computation above, applied to the
function $\sigma\mapsto f(t+\sigma)$ on $(0,h)$, yields
$$
\|r_{t,h}\|^2_{\mathcal H}\le\frac2\pi\,(h+\pi)\,\|f\|^2_{L^2(t,t+h)}\longrightarrow0\qquad\hbox{as }h\to0^+,
$$
uniformly in $t$, by the absolute continuity of the integral. Hence, by \eqref{wsplit},
$$
\|w(t+h)-w(t)\|_{\mathcal H}\le\|(e^{ihH}-I)w(t)\|_{\mathcal H}+\|r_{t,h}\|_{\mathcal H}\to0,
$$
which gives right continuity at $t$. For left continuity at $t\in(0,T]$, apply \eqref{wsplit} at the point $t-h$: $w(t-h)=e^{-ihH}\big(w(t)-r_{t-h,h}\big)$, so that
$$
\|w(t)-w(t-h)\|_{\mathcal H}\le\|(I-e^{-ihH})w(t)\|_{\mathcal H}+\|r_{t-h,h}\|_{\mathcal H}\longrightarrow0\qquad\hbox{as }h\to0^+ .
$$
Thus $u\in C([0,T];\mathcal H)$.

\emph{Weak formulation.} The free part $e^{itH}u_0$ satisfies \eqref{weakform} with $f=0$, since
$\frac{d}{dt}(e^{itH}u_0,\varphi)=\frac{d}{dt}(u_0,e^{-itH}\varphi)=i(e^{itH}u_0,H\varphi)$ for $\varphi\in\D(H)$. It remains to show that
\be\label{weakw}
(w(t),\varphi)_{\mathcal H}=i\,\conj{\varphi(O)}\int_0^tf(s)\,ds+i\int_0^t(w(r),H\varphi)_{\mathcal H}\,dr,\qquad\varphi\in\D(H).
\ee
Let first $\varphi\in W$ (see the proof of Theorem \ref{spectralrep}(d)), so that $\FF\varphi$ is continuous with compact support in $(0,+\infty)$.
Using $e^{i(t-s)k^2}=1+ik^2\int_s^te^{i(r-s)k^2}dr$ and Fubini's theorem (justified since the integrand is bounded by
$2|f(s)|(1+k^2)|(\FF\varphi)(k)|$, which is integrable on $\{0<s<r<t\}\times\supp\FF\varphi$),
\begin{align*}
(w(t),\varphi)_{\mathcal H}&=\frac{i}{2\pi}\int_0^{+\infty}\conj{\psi(O,k)}\,\conj{(\FF\varphi)(k)}\int_0^te^{i(t-s)k^2}f(s)\,ds\,dk\\
&=i\,\conj{\Big(\frac1{2\pi}\int_0^{+\infty}\psi(O,k)(\FF\varphi)(k)\,dk\Big)}\int_0^tf(s)\,ds\\
&\qquad+i\int_0^t\frac1{2\pi}\int_0^{+\infty}(\FF w(r))(k)\,\conj{k^2(\FF\varphi)(k)}\,dk\,dr\\
&=i\,\conj{\varphi(O)}\int_0^tf(s)\,ds+i\int_0^t(w(r),H\varphi)_{\mathcal H}\,dr,
\end{align*}
where we used \eqref{traceformula} and Theorem \ref{spectralrep}(c). Each term of \eqref{weakw} is continuous with respect to the graph norm of
$\varphi$ (for $\varphi(O)$ by Sobolev's embedding, and for the last term because $w$ is bounded on $[0,t]$). Since $W$ is a core for the restriction
of $H$ to $\Hac$, \eqref{weakw} holds for every $\varphi\in\D(H)\cap\Hac$. Finally, for $\varphi\in\D(H)$ we write $\varphi=P_{pp}\varphi+P_{ac}\varphi$;
then $P_{pp}\varphi\in\D(H)$, $(P_{pp}\varphi)(O)=0$ (proof of Theorem \ref{spectralrep}(d)), and $(w(r),P_{pp}\varphi)=(w(r),HP_{pp}\varphi)=0$ because
$w(r)\in\Hac$ and $HP_{pp}\varphi\in\Hpp$. Hence \eqref{weakw} holds for all $\varphi\in\D(H)$, and $u$ satisfies \eqref{weakform}.

\emph{Uniqueness.} The difference $v$ of two weak solutions satisfies $v(0)=0$ and
$$(v(t),\varphi)_{\mathcal H}=\int_0^t(v(s),(iH)^*\varphi)_{\mathcal H}\,ds\qquad\hbox{for all }\varphi\in\D(H)=\D((iH)^*);$$
hence, by Ball's theorem \cite{ball}, $v\equiv0$.
\end{proof}

\begin{remark}\label{ringuncontrolled}
Since the eigenfunctions $\varphi^{(2k)}$ vanish at the vertex, the control has no effect on the component $P_{pp}u$, which evolves freely.
\end{remark}

For $f\in L^2(0,T)$ we introduce
\be\label{LambdaT}
\Lambda_Tf:=-i\int_0^Te^{-isH}Bf(s)\,ds,\qquad\hbox{i.e.}\qquad P_{pp}\Lambda_Tf=0,\quad (\FF\Lambda_Tf)(k)=-i\,\conj{\psi(O,k)}\,\widehat f(k^2).
\ee
By \eqref{solformula}, the solution of \eqref{pbfirstorderch} satisfies $u(T)=e^{iTH}\big(u_0-\Lambda_Tf\big)$, so that
\be\label{RTM}
\mathcal R_T^M(u_0)=e^{iTH}\big(u_0-\Lambda_T(\mathcal H_T^M)\big),\qquad
\mathcal N_T^M:=\{u_0\in\mathcal H;\ 0\in\mathcal R_T^M(u_0)\}=\Lambda_T(\mathcal H_T^M).
\ee

\begin{lemma}\label{compactness}
$\Lambda_T:L^2(0,T)\to\Hac$ is a compact operator and $\|\Lambda_Tf\|^2_{\mathcal H}\le\frac2\pi(T+\pi)\|f\|^2_{L^2(0,T)}$.
\end{lemma}

\begin{proof}
The bound is \eqref{admissibility}. For $K>0$ let $\Lambda_T^K$ be defined by $P_{pp}\Lambda_T^Kf=0$ and $\FF\Lambda_T^Kf=\mathbf 1_{(0,K)}\FF\Lambda_Tf$.
As in the proof of Proposition \ref{wellposed},
$$\|\Lambda_Tf-\Lambda^K_Tf\|^2_{\mathcal H}\le\frac2\pi\int_{K^2}^{+\infty}|\widehat f(\lambda)|^2\frac{d\lambda}{2\sqrt\lambda}\le\frac2K\|f\|^2_{L^2(0,T)},$$
so $\Lambda_T^K\to\Lambda_T$ in operator norm. Each $\FF\Lambda_T^K$ is an integral operator from $L^2(0,T)$ to $\Ltwok$ with kernel
$-i\conj{\psi(O,k)}e^{-isk^2}\mathbf 1_{(0,K)}(k)$, which is square integrable on $(0,+\infty)\times(0,T)$; hence $\Lambda_T^K$ is Hilbert--Schmidt,
and $\Lambda_T$ is compact as a norm limit of compact operators.
\end{proof}

\subsection*{Proof of Theorem \ref{mainresult1}}
We use the following form of the Paley--Wiener theorem \cite[Theorem 19.3]{rudin}.

\begin{lemma}\label{PW}
An entire function $E$ is the Fourier--Laplace transform $\widehat f$ of some $f\in L^2(0,T)$ if and only if $E|_\RR\in L^2(\RR)$ and
$|E(\lambda)|\le Ce^{T\max(\Ima\lambda,0)}$ for all $\lambda\in\CC$. In that case $f(t)=\frac1{2\pi}\int_\RR E(\lambda)e^{it\lambda}d\lambda$.
\end{lemma}

\begin{proof}
If $f\in L^2(0,T)$, then $|\widehat f(\lambda)|\le\int_0^T|f(s)|e^{s\Ima\lambda}ds\le\sqrt T\|f\|_{L^2}e^{T\max(\Ima\lambda,0)}$.
Conversely, $F(\lambda):=e^{iT\lambda/2}E(\lambda)$ satisfies $|F(\lambda)|\le Ce^{\frac T2|\Ima\lambda|}$ and $F|_\RR\in L^2$, so by the
Paley--Wiener theorem $F$ is the Fourier transform of a function $g\in L^2(-\frac T2,\frac T2)$; then $f(s)=g(s-\frac T2)$ is supported in $[0,T]$ and $\widehat f=E$.
The inversion formula is Plancherel's theorem.
\end{proof}

\begin{proof}[Proof of Theorem \ref{mainresult1}]
Let $f\in L^2(0,T)$ and let $u$ be the corresponding solution. By Theorem \ref{spectralrep}, $u(T)=0$ if and only if $P_{pp}u(T)=0$ and
$\FF u(T)=0$. By \eqref{solformula} and the unitarity of $e^{iTH}$, this is equivalent to
\be\label{nullcond}
P_{pp}u_0=0\qquad\hbox{and}\qquad (\FF u_0)(k)=-i\,\conj{\psi(O,k)}\,\widehat f(k^2)\quad\hbox{for a.e. } k>0 .
\ee
By \eqref{Hppexplicit}, $P_{pp}u_0=0$ is (C1). Since $\conj{\psi(O,k)}=2(1+e^{-ikL})/(3-e^{-ikL})$ vanishes only on a discrete set, the
second condition in \eqref{nullcond} is equivalent to $\widehat f(\lambda)=G_{u_0}(\lambda)$ for a.e. $\lambda>0$.
Note also that two entire functions which coincide a.e. on $(0,+\infty)$ coincide everywhere; hence $E_{u_0}$ is unique when it exists.

\emph{Necessity.} If $f\in\mathcal H_T^M$ drives $u_0$ to zero, then (C1) holds and, by Lemma \ref{PW}, $E_{u_0}:=\widehat f$ satisfies (C2);
moreover $f_{u_0}=f$ by Fourier inversion, so (C3) holds.

\emph{Sufficiency.} If (C1)--(C3) hold, Lemma \ref{PW} shows that $f_{u_0}\in L^2(\RR)$ vanishes outside $[0,T]$ and $\widehat{f_{u_0}}=E_{u_0}$;
by (C3), $f_{u_0}\in\mathcal H^M_T$, and $\widehat{f_{u_0}}=G_{u_0}$ a.e. on $(0,+\infty)$, so that $f_{u_0}$ drives $u_0$ to zero.

\emph{Uniqueness.} If $f,g\in L^2(0,T)$ both drive $u_0$ to zero, then $\widehat{f-g}$ vanishes a.e. on $(0,+\infty)$. Being entire, it vanishes
identically, and $f=g$.
\end{proof}

\begin{remark}\label{minimalM}
Since the control is unique, the smallest bound for which $u_0$ is null-controllable at time $T$ is $M^*(u_0)=\|f_{u_0}\|_{L^\infty(0,T)}$,
and $u_0$ is null-controllable at time $T$ for some $M>0$ if and only if (C1), (C2) hold and $f_{u_0}\in L^\infty(0,T)$.
Condition (C2) does not depend on $M$; it only depends on $T$ through the growth condition \eqref{growth}.
Moreover the sets $\mathcal N_T^M$ are monotone: $\mathcal N_T^M=M\,\mathcal N_T^1$ and $\mathcal N_T^M\subset\mathcal N_{T'}^{M'}$ whenever
$T\le T'$ and $M\le M'$. Indeed, if $u_0=\Lambda_Tf$, then $u_0=\Lambda_{T'}\tilde f$, where $\tilde f$ is the extension of $f$ by zero to $(0,T')$,
since $\widehat{\tilde f}=\widehat f$. In particular, if $u_0$ is null-controllable at time $T$, then $M^*(u_0)$ is a nonincreasing function of $T$.
\end{remark}

\subsection*{States with compactly supported tail}

\begin{proof}[Proof of Theorem \ref{localized-obstruction}]
Let $c=c(k)$, $s=s(k)$ be as in \eqref{cs}. For $k>0$ we have
$\conj{S(k)}=\frac{c-2is}{c+2is}$, $\conj{A(k)}=\frac{2}{c+2is}$, $\conj{\psi(O,k)}=\frac{2c}{c+2is}$, hence
$(c+2is)(\FF u_0)(k)=\Phi(k)$ with
$$
\Phi(k):=\int_0^au_{0,1}(x)\Big[(c+2is)e^{ikx}+(c-2is)e^{-ikx}\Big]dx+2\int_0^Lu_{0,2}(x)\cos\big(k(x-\tfrac L2)\big)\,dx .
$$
The function $\Phi$ extends to an even entire function of $k$ such that $|\Phi(k)|\le C_0e^{\tau|k|}$ with $\tau=a+L/2$.

Assume that $f\in L^2(0,T)$ drives $u_0$ to zero. By \eqref{nullcond}, the entire function $E:=\widehat f$ satisfies
$-2i\cos(kL/2)\,E(k^2)=\Phi(k)$, i.e. $2\cos(kL/2)\,E(k^2)=i\Phi(k)$, for a.e. $k>0$, hence for all $k\in\CC$ by analyticity.

\emph{Step 1: $E$ has order at most $1/2$.} Let $w=kL/2=\alpha+i\beta$ with $|w|=n\pi$, $n\in\NN^*$, and set $c_1:=1/3$. If $|\beta|\ge1$, then
$|\cos w|\ge\sinh|\beta|\ge\frac{1-e^{-2}}{2}e^{|\beta|}\ge c_1e^{|\beta|}$. If $|\beta|<1$, then $\big|\,|\alpha|-n\pi\big|=\frac{\beta^2}{n\pi+|\alpha|}\le\frac1{n\pi}\le\frac1\pi$, so that
$|\cos w|\ge|\cos\alpha|\ge\cos\frac1\pi> \frac e3\ge c_1e^{|\beta|}$. Hence on the circles $|\lambda|=r_n^2$, $r_n:=2n\pi/L$, writing $\lambda=k^2$ with $|k|=r_n$, we get
$|E(\lambda)|\le\frac{C_0}{2c_1}e^{\tau r_n}$, and by the maximum principle this bound holds on $\{|\lambda|\le r_n^2\}$. Since
$r_n\le\sqrt{|\lambda|}+2\pi/L$ when $r_{n-1}^2<|\lambda|\le r_n^2$ (with $r_0:=0$), we obtain $|E(\lambda)|\le C_2e^{\tau\sqrt{|\lambda|}}$ on $\CC$.

\emph{Step 2: $E\equiv0$.} For $\Ima\lambda\le0$ we have $|E(\lambda)|\le\|f\|_{L^1(0,T)}$. On the real axis the same bound holds, and in the
upper half-plane $E$ has order at most $1/2<1$; by the Phragm\'en--Lindel\"of principle in a half-plane \cite[Section 1.4]{boas},
$|E|\le\|f\|_{L^1}$ there as well. Thus $E$ is a bounded entire function, hence constant by Liouville's theorem, and $E(\lambda)\to0$ as
$\lambda\to+\infty$ by the Riemann--Lebesgue lemma. Therefore $E\equiv0$, i.e. $f=0$.

\emph{Conclusion.} By \eqref{nullcond}, $\FF u_0=0$ and $P_{pp}u_0=0$, so $u_0=0$ by Theorem \ref{spectralrep}(b).
\end{proof}

\begin{remark}
Theorem \ref{localized-obstruction} shows that conditions (C1)--(C3) cannot be replaced by a support condition of the type
$\supp u_0\subset[0,T]$. It also shows that every nonzero null-controllable state
has an unbounded essential support on the half-line, in accordance
with the infinite speed of propagation of the Schr\"odinger equation. Step 1 can be sharpened: since
$|\Phi(k)|\le C_0e^{(a+L/2)|\Ima k|}$ and $|\cos(kL/2)|\ge c_1e^{L|\Ima k|/2}$ on the circles $|k|=r_n$, one actually gets
$|E(k^2)|\le Ce^{a|\Ima k|}$ on these circles; we do not need this refinement.
\end{remark}

\subsection*{Proof of Corollary \ref{maincorollary} and examples}

\begin{proof}[Proof of Corollary \ref{maincorollary}]
(ii) $\mathcal H_T^M$ is convex, balanced, closed and bounded in $L^2(0,T)$, hence weakly compact. By Lemma \ref{compactness}, $\Lambda_T$ is
compact, so it maps weakly convergent sequences onto strongly convergent ones, and $\mathcal N_T^M=\Lambda_T(\mathcal H^M_T)$ is a compact convex balanced
subset of $\Hac$. Since $\Hac$ is infinite-dimensional, a compact subset of $\Hac$ has empty interior. By \eqref{RTM}, $\mathcal R_T^M(u_0)$ is closed,
so $0\in\conj{\mathcal R_T^M(u_0)}$ if and only if $0\in\mathcal R_T^M(u_0)$. The density of $\bigcup_M\mathcal N^M_T=\Lambda_T(L^\infty(0,T))$ in $\Hac$
follows from Theorem \ref{uniquecont} below: since $\Lambda_T^*=i\Gamma_T$ (Proposition \ref{obsadmissible}), the closure of the range of $\Lambda_T$
is $(\ker\Gamma_T)^\perp=\Hpp^\perp=\Hac$, and $L^\infty(0,T)$ is dense in $L^2(0,T)$. Finally, if $P_{pp}u_0=0$ and $\eps>0$, choose $v=\Lambda_Tf\in\Lambda_T(L^\infty(0,T))$ with
$\|u_0-v\|<\eps$; then $\|u(T)\|=\|u_0-v\|<\eps$ for the control $f$, which belongs to $\mathcal H_T^M$ with $M=\|f\|_{L^\infty}$. If $P_{pp}u_0\neq0$, then
$\|u(T)\|\ge\|P_{pp}u(T)\|=\|P_{pp}u_0\|$ for every control $f\in L^2(0,T)$, by Remark \ref{ringuncontrolled}.

(i) follows from the last argument.

(iii) By Remark \ref{minimalM} (whose argument applies verbatim to $L^2$ controls), the subspaces $\Lambda_T(L^2(0,T))$ increase with $T$, so that
$\mathcal N=\bigcup_{T>0}\Lambda_T(L^2(0,T))$ is a linear subspace of $\Hac$, which is dense by (ii). Moreover
$$
\mathcal N=\bigcup_{n,m\in\NN^*}\Lambda_n(B_{n,m}),\qquad B_{n,m}:=\{f\in L^2(0,n);\ \|f\|_{L^2(0,n)}\le m\}.
$$
As in (ii), each $\Lambda_n(B_{n,m})$ is compact, hence closed with empty interior in the infinite-dimensional Banach space $\Hac$. Thus $\mathcal N$ is a countable
union of nowhere dense sets, i.e. of first category, and by Baire's theorem its complement in $\Hac$ is residual (in particular nonempty and dense).
\end{proof}

\begin{example}\label{example1}
Let $f\in L^\infty(0,T)$ with $\|f\|_{L^\infty}=M$ and let $u_0^f:=\Lambda_Tf$, i.e.
$$
u_0^f(x)=-\frac{i}{2\pi}\int_0^{+\infty}\conj{\psi(O,k)}\,\widehat f(k^2)\,\psi(x,k)\,dk ,
$$
whenever this integral converges absolutely (this follows from \eqref{inverse} by dominated convergence, since $|\psi(x,k)|\le2$).
Then $u^f_0$ is null-controllable at time $T$, $f$ is the unique control steering it to zero, and $u_0^f$ is not null-controllable with a bound
$M'<M$. For instance, for $f\equiv M$ on $(0,T)$ we get $(\FF u_0^f)(k)=-M\,\conj{\psi(O,k)}\,\frac{1-e^{-iTk^2}}{k^2}$, which is bounded near $k=0$ and
$O(k^{-2})$ at infinity, so that the integral above is absolutely convergent and $u_0^f$ is bounded and continuous on each edge. By Theorem \ref{localized-obstruction},
the half-line component of $u_0^f$ does not have bounded support.
\end{example}

\section{Observability of the Schr\"odinger system} \label{sec2}
The adjoint of the control system \eqref{pbfirstorderch} is the free Schr\"odinger equation observed at the vertex.

\begin{proposition}\label{obsadmissible}
For $\varphi\in\D(H)$ set $(\Gamma_T\varphi)(s)=(e^{isH}\varphi)(O)$, $s\in(0,T)$. Then
\be\label{obsest}
\int_0^T|(e^{isH}\varphi)(O)|^2\,ds\le\frac2\pi(T+\pi)\,\|\varphi\|^2_{\mathcal H},
\ee
so that $\Gamma_T$ extends to a bounded operator from $\mathcal H$ to $L^2(0,T)$. Moreover $\Lambda_T^*=i\Gamma_T$, i.e.
\be\label{duality}
(\Lambda_Tf,\varphi)_{\mathcal H}=-i\int_0^Tf(s)\,\conj{(\Gamma_T\varphi)(s)}\,ds,\qquad f\in L^2(0,T),\ \varphi\in\mathcal H .
\ee
\end{proposition}

\begin{proof}
For $\varphi\in\D(H)$, \eqref{traceformula} and Theorem \ref{spectralrep}(c) give
$(e^{isH}\varphi)(O)=\frac1{2\pi}\int_0^{+\infty}e^{isk^2}(\FF\varphi)(k)\psi(O,k)\,dk$, and \eqref{LambdaT} gives
$$(\Lambda_Tf,\varphi)_{\mathcal H}=-\frac{i}{2\pi}\int_0^{+\infty}\conj{\psi(O,k)}\,\widehat f(k^2)\,\conj{(\FF\varphi)(k)}\,dk.$$
Inserting
$\widehat f(k^2)=\int_0^Tf(s)e^{-isk^2}ds$ and using Fubini's theorem (justified since $\FF\varphi\in L^1(0,+\infty)$ for $\varphi\in\D(H)$) yields
\eqref{duality} for $\varphi\in\D(H)$. Then \eqref{obsest}
follows from Lemma \ref{compactness} by duality, and \eqref{duality} extends to $\varphi\in\mathcal H$ by density.
\end{proof}

\begin{theorem}[$L^1$-observability]\label{L1obs}
Let $T>0$, $M>0$ and $u_0\in\mathcal H$. Then $u_0$ is null-controllable at time $T$ (with controls in $\mathcal H^M_T$) if and only if
\be\label{L1obsineq}
|(u_0,\varphi)_{\mathcal H}|\le M\,\|\Gamma_T\varphi\|_{L^1(0,T)}\qquad\hbox{for all }\varphi\in\D(H)
\ee
(equivalently, for all $\varphi\in\mathcal H$). Moreover, setting
$$
M^*(u_0):=\sup\Big\{\frac{|(u_0,\varphi)_{\mathcal H}|}{\|\Gamma_T\varphi\|_{L^1(0,T)}};\ \varphi\in\mathcal H,\ \Gamma_T\varphi\neq0\Big\}
\quad\hbox{if } P_{pp}u_0=0,\qquad M^*(u_0):=+\infty\quad\hbox{otherwise},
$$
$u_0$ is null-controllable at time $T$ for some bound if and only if $M^*(u_0)<\infty$; in that case $M^*(u_0)$ is the smallest
admissible bound and $M^*(u_0)=\|f_{u_0}\|_{L^\infty(0,T)}$.
\end{theorem}

\begin{proof}
Both sides of \eqref{L1obsineq} are continuous on $\mathcal H$ by Proposition \ref{obsadmissible} and the inequality
$\|\cdot\|_{L^1(0,T)}\le\sqrt T\|\cdot\|_{L^2(0,T)}$, so it is enough to consider $\varphi\in\mathcal H$.
If $u_0=\Lambda_Tf$ with $f\in\mathcal H^M_T$, then \eqref{duality} gives \eqref{L1obsineq}. Conversely, assume $u_0\notin\mathcal N^M_T$. Since
$\mathcal N^M_T$ is closed and convex (Corollary \ref{maincorollary}(ii)), the Hahn--Banach theorem applied in the real Hilbert space
$(\mathcal H,\Rea(\cdot,\cdot)_{\mathcal H})$ gives $\varphi\in\mathcal H$ with
$$
\Rea(u_0,\varphi)_{\mathcal H}>\sup_{f\in\mathcal H^M_T}\Rea(\Lambda_Tf,\varphi)_{\mathcal H}=\sup_{|f|\le M}\Rea\Big(-i\int_0^Tf\,\conj{\Gamma_T\varphi}\,ds\Big)=M\|\Gamma_T\varphi\|_{L^1(0,T)},
$$
the supremum being attained at $f=iM\,\Gamma_T\varphi/|\Gamma_T\varphi|$ (and $f=0$ where $\Gamma_T\varphi=0$). Hence \eqref{L1obsineq} fails.

For the last assertion, note that if $P_{pp}u_0=0$ and $\Gamma_T\varphi=0$, then $\varphi\in\Hpp$ by Theorem \ref{uniquecont}, so $(u_0,\varphi)=0$;
thus, when $P_{pp}u_0=0$, \eqref{L1obsineq} holds if and only if $M\ge M^*(u_0)$. If $P_{pp}u_0\ne0$, $u_0$ is never null-controllable
(Corollary \ref{maincorollary}(i)). The identity $M^*(u_0)=\|f_{u_0}\|_{L^\infty(0,T)}$ then follows from the uniqueness of the control (Theorem \ref{mainresult1}
and Remark \ref{minimalM}).
\end{proof}

\begin{theorem}[Unique continuation]\label{uniquecont}
Let $T>0$ and $\varphi\in\mathcal H$. Then $(e^{isH}\varphi)(O)=0$ for a.e. $s\in(0,T)$ if and only if $\varphi\in\Hpp$.
\end{theorem}

\begin{proof}
If $\varphi\in\Hpp$, then $\FF\varphi=0$ and \eqref{duality} gives $\Gamma_T\varphi=0$. Conversely, assume $\Gamma_T\varphi=0$ and set
$m(\lambda):=(\FF\varphi)(\sqrt\lambda)\,\psi(O,\sqrt\lambda)/(2\sqrt\lambda)$ for $\lambda>0$. Since $|\psi(O,k)|\le2$ and $dk=d\lambda/(2\sqrt\lambda)$,
$$
\int_0^1|m(\lambda)|\,d\lambda\le2\int_0^1|(\FF\varphi)(k)|\,dk<\infty,\qquad
\int_1^{+\infty}|m(\lambda)|^2\,d\lambda\le2\int_1^{+\infty}\frac{|(\FF\varphi)(k)|^2}{k}\,dk<\infty .
$$
By \eqref{duality} and \eqref{LambdaT}, for all $g\in C^\infty_c(0,T)$, with $\check g(\lambda):=\int g(s)e^{is\lambda}ds$ (so that $\widehat{\conj g}=\conj{\check g}$),
\be\label{mvanish}
0=i\big(\Lambda_T\conj g,\varphi\big)_{\mathcal H}=\frac1{2\pi}\int_0^{+\infty}\conj{\check g(\lambda)}\,\conj{m(\lambda)}\,d\lambda .
\ee
Consider $F(\sigma):=\int_0^{+\infty}m(\lambda)e^{i\sigma\lambda}d\lambda$ for $\Ima\sigma>0$. Write $F=F_1+F_2$ with
$F_1(\sigma)=\int_0^1m(\lambda)e^{i\sigma\lambda}d\lambda$, which is bounded and continuous on $\Ima\sigma\ge0$, and
$F_2(\sigma)=\int_1^{+\infty}m(\lambda)e^{i\sigma\lambda}d\lambda$, which belongs to the Hardy space $H^2(\CC_+)$ of the upper half-plane
(Paley--Wiener), with boundary values $F_2(s)=\int_1^{+\infty}m(\lambda)e^{is\lambda}d\lambda\in L^2(\RR)$. By \eqref{mvanish} (after conjugation) and Parseval's identity,
$\int_\RR F(s)g(s)\,ds=\int_0^{+\infty}m\,\check g\,d\lambda=0$ for all $g\in C_c^\infty(0,T)$, so the boundary function of $F$ vanishes a.e. on $(0,T)$.
Now $\sigma\mapsto F(\sigma)/(\sigma+i)$ belongs to $H^2(\CC_+)$ and its boundary values vanish on a set of positive measure; hence it vanishes
identically \cite[Chapter II]{garnett}. Thus $F\equiv0$; in particular the Laplace transform $F(iy)=\int_0^{+\infty}m(\lambda)e^{-y\lambda}d\lambda$
vanishes for all $y>0$, so $m=0$ a.e. Since $\psi(O,k)\neq0$ except on a discrete set, $\FF\varphi=0$, i.e. $\varphi\in\Hpp$.
\end{proof}

\begin{theorem}[Lack of exact observability]\label{noexactobs}
For every $T>0$ there is no constant $C>0$ such that
\be\label{noobsL2}
\|P_{ac}\varphi\|^2_{\mathcal H}\le C\int_0^T|(e^{isH}\varphi)(O)|^2ds\qquad\hbox{for all }\varphi\in\mathcal H .
\ee
A fortiori, since $\|\Gamma_T\varphi\|_{L^1(0,T)}\le\sqrt T\|\Gamma_T\varphi\|_{L^2(0,T)}$, there is no constant $C>0$ such that
\be\label{noobs}
\|P_{ac}\varphi\|_{\mathcal H}\le C\,\|\Gamma_T\varphi\|_{L^1(0,T)}\qquad\hbox{for all }\varphi\in\mathcal H .
\ee
\end{theorem}

\begin{proof}
By Lemma \ref{compactness}, the operator
$\Lambda_T:L^2(0,T)\to\Hac$ is compact. Since
$\Gamma_T=-i\Lambda_T^*$, the observation operator
$\Gamma_T:\mathcal H\to L^2(0,T)$ is also compact.
Let $(\varphi_n)_{n\ge1}$ be an orthonormal sequence in the
infinite-dimensional space $\Hac$. Then
$\varphi_n\rightharpoonup0$ in $\mathcal H$, and compactness gives
$\|\Gamma_T\varphi_n\|_{L^2(0,T)}\to0$, while
$\|P_{ac}\varphi_n\|_{\mathcal H}=\|\varphi_n\|_{\mathcal H}=1$.
Hence \eqref{noobsL2} cannot hold. Since \eqref{noobs} would imply \eqref{noobsL2} with the constant $C^2T$, \eqref{noobs} fails as well.
\end{proof}

\begin{remark}
Theorems \ref{uniquecont} and \ref{noexactobs} show that the free Schr\"odinger group on the tadpole graph is approximately, but not exactly,
observable from the vertex on $\Hac$. The obstruction comes from the half-line $R_1$, along which wave packets escape to infinity without returning
to the vertex; compare with \cite{ozsari} for the half-line and with \cite{micuzuazua,fardkhal} for the heat equation. In terms of the dual
problem, the failure of \eqref{noobs} is equivalent to the fact that no ball of $\Hac$ is contained in $\mathcal N_T^M$, in accordance with
Corollary \ref{maincorollary}(ii).
\end{remark}



\end{document}